\documentclass[11pt]{article}

\usepackage{amsmath,amssymb,amsthm,mathtools}
\usepackage{mathrsfs}
\usepackage{indentfirst}
\usepackage{microtype}
\usepackage[numbers,sort&compress]{natbib}
\usepackage[colorlinks=true,linkcolor=blue,citecolor=blue,urlcolor=blue]{hyperref}

\newtheorem{definition}{Definition}[section]
\newtheorem{theorem}[definition]{Theorem}
\newtheorem{lemma}[definition]{Lemma}
\newtheorem{corollary}[definition]{Corollary}
\newtheorem{proposition}[definition]{Proposition}
\newtheorem{remark}{Remark}[section]

\newtheorem*{availability of data and material}{Availability of Data and Material}
\newtheorem*{conflict of interest}{Conflict of interest}

\newcommand{\F}{\mathbb F}
\newcommand{\PG}{\operatorname{PG}}
\newcommand{\Tr}{\operatorname{Tr}}

\begin{document}
\baselineskip=19pt

\title{	A complete characterization of a class of \\trivariate permutations over $\mathbb{F}_{2^m}$ }
\author{Xuan Pang$^a$, Danyao Wu$^b$, Pingzhi Yuan$^a$$^*$ \\
\small \it  $^a$School of Mathematical Sciences, South China Normal University, \\
\small \it  Guangzhou, 510631, P. R. China\\
\small \it  $^b$School of Computer Science and Technology, Dongguan University of Technology,\\
\small \it   Dongguan 523808, P. R. China \\
}
\date{}
\maketitle

\begin{abstract}
Let $Q=2^m$ and $q=2^i$, where $1\leq i<m$ and $\gcd(i,m)=1$. In this paper, we completely characterize the permutation property of a class of trivariate functions over $\mathbb F_Q^3$ of the form
$$G(x,y,z)=(x^{q+1}+a_2yz^q,\, x^qz+y^{q+1},\, a_3xy^q+z^{q+1}).$$
In particular, for $m>3$ and $a_2a_3\ne0$, we prove that $G$ permutes $\mathbb F_Q^3$ if and only if $m$ is odd with $3\mid m$, $a_3=a_2^{-1}$, and $a_2\notin(\mathbb F_Q^*)^7$.
As an application, we completely resolve the permutation assertion of a conjecture of Beierle et al. (Finite Fields Appl. 81:102049(2022)).  Furthermore, we construct additional trivariate permutation functions for every odd extension degree $m>3$. These results extend previous classifications and provide new insights into the permutation properties of trivariate mappings over finite fields.


\end{abstract}

\section{Introduction}

Let $Q=2^m$ with $m\geq1$, and let $\F_Q$ denote
the finite field with $Q$ elements, with multiplicative
group $\F_Q^*$. A polynomial $f\in\F_Q[x]$ is called
a \emph{permutation polynomial} of $\F_Q$ if it induces
a bijection on $\F_Q$. A function $F:\F_Q^r\to\F_Q^r$ is called almost perfect nonlinear (APN) if, for every
$a\in\F_Q^r\setminus\{0\}$ and every $b\in\F_Q^r$, the equation $F(x+a)+F(x)=b$ has at most two solutions in $\F_Q^r$.

Permutation polynomials and APN functions have
important applications in coding theory and
cryptography~\cite{Carlet2021,LaigleChapuy2007,
Handbook2013,Hou2015}. In particular, APN permutations
are of special interest in the design of substitution
boxes, as they combine invertibility with optimal
differential uniformity, a desirable property for
resistance against differential
cryptanalysis~\cite{BihamShamir1991,Nyberg1994}.
For further background on permutation polynomials
and APN functions, we refer the reader to~\cite{Carlet2021}.


Motivated by two sporadic quadratic APN permutations over $\mathbb{F}_{2^9}$ discovered in~\cite{BL2022}, Beierle, et al.~\cite{BCLP2022} introduced and studied the following family of trivariate functions:
\begin{equation}\label{eq:C_u}
C_u(x,y,z)=(x^3+uy^2z,\ y^3+uz^2x,\ z^3+ux^2y),
\end{equation}
where $u\in\F_Q^*$. They proved that for $m=3$ and $u \in \mathbb{F}_8^* \setminus \{1\}$, $C_u$ is an APN permutation. For~$m > 3$, they conjectured that $C_u$ is neither APN functions nor a permutation~\cite[Conjecture 1]{BCLP2022}. The APN part of this conjecture was resolved by Bartoli and Timpanella~\cite{BT2022}, together with the computations in~\cite[Remarks 4 and 5]{BCLP2022}. However, the permutation part requires a separate investigation.

 For even $m$, the restriction $C_u(x,0,0)=(x^3,0,0)$ shows that $C_u$ cannot be a permutation. For odd $m$, Bartoli et al.~\cite{Bartoli2027non-permutation} proved that $C_u$ is not a permutation if $u\in(\F_Q^*)^7$ or $m\geq23$. Note that $3\nmid m$ implies $\gcd(7,Q-1)=1$, in which case every nonzero $u$ is a seventh power. Therefore, the only open cases for odd $m>3$ are $m=9,15,21$ with $u\notin(\mathbb{F}_Q^*)^7$.

Although the family~$C_u$ does not yield new APN permutations for $m>3$, the trivariate approach has proved successful in constructing other infinite families of APN or permutations. In particular, Li and Kaleyski~\cite{LK2024} generalized the two known sporadic APN permutations into infinite families of trivariate APN functions. 
Their constructions subsequently motivated further investigations into the permutation properties and equivalence of multivariate APN~\cite{Shi2025,Bartoli2026Infinie}. More recently, Bartoli et al.~\cite{Bartoli2027non-permutation} considered an eight-parameter generalization of the first Li--Kaleyski family, namely, $$\big(x^{q+1}+x^qz+yz^q, x^qz+y^{q+1},xy^q+y^qz+z^{q+1}\big),$$ and showed that, under a non-degeneracy condition, this family can be reduced, up to affine equivalence, to the following four-parameter family:
\begin{equation}\label{eq:G}
\begin{aligned}
G_{a_1,a_2,a_3,a_4}(x,y,z)
=\big(x^{q+1}+a_1x^qz+a_2yz^q,\ x^qz+y^{q+1}, \ a_3xy^q+a_4y^qz+z^{q+1}\big),
\end{aligned}
\end{equation}
where $q=2^i$ with $1\le i<m$ and $\gcd(i,m)=1$, and $a_1,a_2,a_3,a_4\in\F_Q$. For $m=3$, they obtained a complete computational classification of the permutation members of \eqref{eq:G}~\cite[Proposition 5.1]{Bartoli2027non-permutation}.  More precisely, for each of $q=2$ and $q=4$, they found exactly 20 parameter tuples for which $G_{a_1,a_2,a_3,a_4}$ is a permutation of $\F_8^3$: 13 of the form $(0,a_2,a_3,0)$ and 7 of the form $(a,1,1,a)$ with $a\in\F_8^*$. These computational results, together with the questions raised by Bartoli et al.~\cite[Section 7]{Bartoli2027non-permutation}, motivate a complete characterization of the permutation property of the subfamily of $G_{a_1,a_2,a_3,a_4}$ with $a_1=a_4=0$ over arbitrary finite extensions of $\F_2$.

The main purpose of this paper is to completely characterize the permutation property of \eqref{eq:G} with $a_1=a_4=0$. For a positive integer $k$, let $(\F_Q^*)^k=\{x^k:x\in\F_Q^*\}$ denote the $k$-th power subgroup of the multiplicative group $\mathbb{F}_Q^*$. Our first main result is stated as follows.

\begin{theorem}\label{thm:main}
Let $a_2,a_3\in\F_Q$. Then
$G(x,y,z)=(x^{q+1}+a_2yz^q,\, x^qz+y^{q+1},\, a_3xy^q+z^{q+1}),$ where~$q=2^i$, $1\le i<m$, and $\gcd(i,m)=1$, permutes $\F_Q^3$ if and only if $m$ is odd and one of the following holds.

(i) $a_2=a_3=0$.

(ii) $3\mid m$, $a_2\in\F_Q^*\setminus(\F_Q^*)^7$ and $a_3=a_2^{-1}$.

(iii) $m=3$, $a_2\in\F_8^*\setminus\{1\}$ and $a_3=a_2^{q+1}$.
\end{theorem}

As a direct application of this characterization, we fully resolve the permutation part of the conjecture by Beierle et al.~\cite[Conjecture 1]{BCLP2022} concerning the $C_u$ family.
Moreover, by applying the permutation criterion
developed in the proof of Theorem~\ref{thm:main},
we show that, for every odd $m>3$ and every
$a_3\in\F_Q^*$, there exists $a_1\in\F_Q^*$
such that $G_{a_1,a_3^{-1},a_3,a_1a_3}$ is a
permutation of $\F_Q^3$. 

The remainder of this paper is organized as follows. In Section~\ref{sec:prelim}, we recall some preliminary results. In Section~\ref{sec:classification}, we prove Theorem~\ref{thm:main}. Section~\ref{sec:applications} is devoted to the permutation property of $C_u$ and the further construction of permutations of the form $G_{a_1,a_2,a_3,a_4}$. Finally, Section~\ref{sec:conclusion} concludes this paper.

\section{Preliminaries}\label{sec:prelim}
Throughout the remainder of this paper, unless otherwise stated, let $Q=2^m$ and $q=2^i$, where $1\le i<m$ and $\gcd(i,m)=1$. Substituting $y=z=0$ into \eqref{eq:G} gives $(x^{q+1},0,0)$. Thus, a necessary condition for \eqref{eq:G} to permute $\F_Q^3$ is $\gcd(q+1,Q-1)=1$. Under the assumption $\gcd(i,m)=1$, this condition is equivalent to $m$ being odd. Hence we assume that $m$ is odd. In particular, $\gcd(q-1,Q-1)=\gcd(q^2-1,Q-1)=1$, and both $x\mapsto x^{q-1}$ and $x\mapsto x^{q+1}$ permute $\F_Q^*$.

Set $N=q^2+q+1$. Since $(q-1)N=q^3-1$, we have
\begin{equation}\label{eq:gcd}
\gcd(N,Q-1)=2^{\gcd(3i,m)}-1=
\begin{cases}
1, & \text{if }3\nmid m,\\
7, & \text{if }3\mid m.
\end{cases}
\end{equation}

To study the permutation property of the trivariate
mapping under consideration, we first establish a
connection between homogeneous polynomial maps on
$\F_Q^3$ and their induced mappings on the projective
plane $\PG(2,Q)$. This approach allows us to reduce
the study of a three-dimensional permutation problem
to a two-dimensional projective one; see, for example,
\cite{Quli2024Constricting_PG}.

Recall that a point $[v]$ of the projective plane
$\PG(2,Q)$ is the one-dimensional subspace generated
by a nonzero vector $v\in\F_Q^3$. For a homogeneous
polynomial map $F:\F_Q^3\to\F_Q^3$, its induced map
on $\PG(2,Q)$ is defined by
$[v]\mapsto[F(v)]$, provided that $F(v)\neq0$
for all $v\neq0$. The following lemma characterizes
the permutation property of $F$ in terms of its
induced map on $\PG(2,Q)$.

\begin{lemma}\label{lem:projective}
Let $d$ be a positive integer with $\gcd(d,Q-1)=1$, and $F:\mathbb{F}_Q^3\to\mathbb{F}_Q^3$ be a homogeneous polynomial map of degree $d$. Then $F$ permutes $\mathbb{F}_Q^3$ if and only if $F(v)\neq0$ for all $v\neq0$ and the induced map $\bar{F}: [v]\mapsto[F(v)]$ permutes $\mathrm{PG}(2,Q)$.
\end{lemma}
\begin{proof}
By homogeneity, we have $F(0)=0$, and $F(\lambda v)=\lambda^dF(v)$ for all $\lambda\in\F_Q$ and $v\in\F_Q^3$. Suppose that $F$ permutes $\F_Q^3$. It follows that $F(v)\ne 0$ for every $v\ne 0$. Moreover, the induced map $[v]\mapsto[F(v)]$ is well defined and surjective, and hence permutes $\PG(2,Q)$.

Conversely, suppose that $F(v)\ne 0$ for every $v\ne 0$ and that $\bar{F}$ permutes $\PG(2,Q)$. Let $F(v)=F(w)$.
If either $v$ or $w$ is zero, then $v=w=0$. Otherwise, the injectivity of $\bar{F}$ implies that $[v]=[w]$, and hence $w=\lambda v$ for some $\lambda\in\F_Q^*$.
By homogeneity, we obtain $F(v)=F(w)=\lambda^dF(v)$.
Since $F(v)\ne 0$, it follows that $\lambda^d=1$.
Together with $\gcd(d,Q-1)=1$, this yields
$\lambda=1$, and hence $v=w$.
Therefore, $F$ permutes $\F_Q^3$.
\end{proof}

\begin{remark}
Lemma~\ref{lem:projective} can also be derived from the
AGW criterion~\cite[Lemma 1.2]{AGW2011} by considering
the natural projection from $\F_Q^3\setminus\{0\}$
onto $\PG(2,Q)$. For clarity and completeness,
we have included a direct proof.
\end{remark}

We next recall a special case of the permutation
criterion established by G\"olo\u{g}lu and K\"olsch
~\cite[Theorem~1.2]{GK2026}
(see also~\cite[Theorem~1.9]{GKplane2026}).
For $a,b\in\F_Q$ with $a\neq0$, let $F=(f_1,f_2,f_3)$, where
\begin{align*}\label{eq:F}
\begin{cases}
f_1(x,y,z)=&x^{q+1}+ay^qz+bx^qy,\\
f_2(x,y,z)=&ay^{q+1}+z^qx+bz^qy,\\
f_3(x,y,z)=&z^{q+1}+x^qy.
\end{cases}
\end{align*}
If $F(x,y,z)\neq(0,0,0)$ for all $(x,y,z)\neq(0,0,0)$, then $F$ induces a well-defined map on $\PG(2,Q)$. Under this condition, G\"olo\u{g}lu and K\"olsch
showed that the induced map permutes $\PG(2,Q)$
if and only if $aX^N+bX^{q+1}+1$ has no root in $\F_Q$.

\begin{lemma}\label{lem:root}
Let $a_1,a_3\in\F_Q$ with $a_3\neq0$. Then $G_{a_1,a_3^{-1},a_3,a_1a_3}$ permutes $\F_Q^3$ if and only if
\begin{equation}\label{eq:rootdual}
X^N+a_1^qX+a_3^{-1}=0
\end{equation}
has no solution in $\F_Q$.
\end{lemma}
\begin{proof}
Write $(g_1,g_2,g_3)=G_{a_1,a_3^{-1},a_3,a_1a_3}$. By interchanging $y$ and $z$ and replacing
$(g_1,g_2,g_3)$ by $(g_1,a_3^{-1}g_3,g_2)$,
we obtain the above map $F$ with
$(a,b)=(a_3^{-1},a_1)$.

We first determine when $G$ has no nonzero zero.
If $x=0$, then $g_2=g_3=0$ implies $y=z=0$.
Hence every nonzero common zero of $g_1,g_2,g_3$
satisfies $x\neq0$.
Since $g_1,g_2,g_3$ are homogeneous of degree $q+1$,
we may assume that $x=1$.
Then $g_2=0$ gives $z=y^{q+1}$.
Substituting this into $g_1$ and $g_3$, we obtain
$g_1=1+a_1y^{q+1}+a_3^{-1}y^N$ and
$g_3=a_3y^qg_1$.
Thus $G$ has no nonzero zero if and only if
$a_3^{-1}X^N+a_1X^{q+1}+1$ has no root in $\F_Q$.

Since $F$ and $G$ are linearly equivalent, the above
root condition also ensures that $F$ has no nonzero
zero. By the result of G\"olo\u{g}lu and K\"olsch
stated above, $F$ induces a permutation of $\PG(2,Q)$.
It then follows from Lemma~\ref{lem:projective}
that $F$, and hence $G$, permutes $\F_Q^3$.
Conversely, if $G$ permutes $\F_Q^3$, then it has
no nonzero zero, and thus $a_3^{-1}X^N+a_1X^{q+1}+1$ has no root in $\F_Q$.

It remains to show that this root condition is
equivalent to \eqref{eq:rootdual} having no solution
in $\F_Q$. Since $\gcd(q-1,Q-1)=1$, substituting $X=x^{q-1}$ and multiplying by $x$ shows that $a_3^{-1}X^N+a_1X^{q+1}+1$ has no root in $\F_Q$ if and only if  the linearized polynomial $L(x)=a_3^{-1}x^{q^3}+a_1x^{q^2}+x$  has no nonzero root, which is equivalent to $L(x)$ permuting~$\F_Q$.

Let $M(y)=y^{q^3}+a_1^qy^q+a_3^{-1}y$. By the invariance of the absolute trace under Frobenius automorphisms, we have $\Tr(yL(x))=\Tr(x^{q^3}M(y))$ for all $x,y\in\F_Q$.
If $L(x)$ permutes $\F_Q$ and $M(y)=0$, then
$\Tr(yL(x))=0$ for all $x\in\F_Q$, which implies $y=0$
by the nondegeneracy of the trace pairing.
Conversely, if $M(y)$ permutes $\F_Q$ and $L(x)=0$,
then $\Tr(x^{q^3}M(y))=0$ for all $y\in\F_Q$,
which implies $x=0$. Thus $L(x)$ permutes $\F_Q$ if and only if $M(x)$ permutes $\F_Q$. For $x\neq0$, we have
$M(x)/x=(x^{q-1})^N+a_1^qx^{q-1}+a_3^{-1}$.
Since $x\mapsto x^{q-1}$ permutes $\F_Q$,
$M(x)$ permutes $\F_Q$ if and only if
\eqref{eq:rootdual} has no solution in $\F_Q$.
This completes the proof.
\end{proof}

\begin{remark}
The equivalent form of the root condition in Lemma~\ref{lem:root} is more convenient for the subsequent analysis.
\end{remark}

The following is a classical result on finite fields.

\begin{lemma}[{\cite[Lemma 7.3]{Lidl1997}}] \label{lem:field_sum}
Let $Q=2^m$ and $\alpha_0,\alpha_1,\dots,\alpha_{Q-1}$ be all elements of $\mathbb{F}_Q$.  For any integer~$k$, we have
\[
\sum_{i=0}^{Q-1}\alpha_i^k=
\begin{cases}
1 & \text{for } Q-1\mid k,\\
0 & \text{for } Q-1\nmid k.
\end{cases}
\]
\end{lemma}

\section{Proof of Theorem~\ref{thm:main}}\label{sec:classification}
In this section, we begin to prove the main theorem. By \eqref{eq:G}, $G=G_{0,a_2,a_3,0}(x,y,z)=(g_1,g_2,g_3)$, where $g_1=x^{q+1}+a_2yz^q$, $g_2=x^qz+y^{q+1}$ and $g_3=a_3xy^q+z^{q+1}$. We first deal with the case $a_2a_3=0$.

\begin{proposition}\label{pro:zero}
If $a_2a_3=0$, then $G_{0,a_2,a_3,0}$ permutes
$\F_Q^3$ if and only if $a_2=a_3=0$.
\end{proposition}
\begin{proof}
First, assume $a_2 = a_3 = 0$. Then $G_{0,0,0,0}(x,y,z) = (x^{q+1}, x^q z + y^{q+1}, z^{q+1})$. For any given $(g_1, g_2, g_3) \in \mathbb{F}_Q^3$, $g_1$ uniquely determines $x$ and $g_3$ uniquely determines $z$. Once $x$ and $z$ are fixed, $g_2 = x^q z + y^{q+1}$ uniquely determines $y$. Hence $G_{0,0,0,0}$ permutes $\mathbb{F}_Q^3$.

Conversely, assume that $a_2 a_3 = 0$ and $(a_2, a_3) \neq (0,0)$, and suppose for the sake of contradiction that $G_{0,a_2,a_3,0}$ permutes $\mathbb{F}_Q^3$. If $a_2 = 0$, then $g_1 = x^{q+1} = 1$ if and only if $x = 1$. Restricting $G_{0,0,a_3,0}$ to the plane $x=1$ therefore yields an injective map $(y,z) \mapsto (y^{q+1}+z,\, z^{q+1}+a_3 y^q)$ on $\mathbb{F}_Q^2$. If $a_3 = 0$, then $g_3 = z^{q+1} = 1$ if and only if $z = 1$. Restricting $G_{0,a_2,0,0}$ to the plane $z=1$ yields an injective map $(x,y) \mapsto (x^{q+1}+a_2 y,\, y^{q+1}+x^q)$ on $\mathbb{F}_Q^2$. Replacing $y$ by $y/a_2$ and scaling the second coordinate by $a_2^{q+1}$, this map is equivalent to $(x,y) \mapsto (x^{q+1}+y,\, y^{q+1}+a_2^{q+1} x^q)$. Thus, in both cases, there exists $b \in \mathbb{F}_Q^*$ such that $H_b(x,y) = (x^{q+1}+y,\, y^{q+1}+bx^q)$ is injective on $\mathbb{F}_Q^2$. We now show that such an injective mapping cannot exist.

Consider the subset $S=\{x^q+x+1:x\in\mathbb{F}_Q\}\subseteq\mathbb{F}_Q$.
We claim that $|S|=Q/2$ and $0\not\in S$. Indeed, for any $x,y\in\mathbb{F}_Q$, we have $x^q+x=y^q+y$ if and only if $(x+y)^q=x+y$. Since $\gcd(i,m)=1$, this holds if and only if $x+y\in \mathbb{F}_2$. Hence the map $x\mapsto x^q+x+1$ is two-to-one on $\mathbb{F}_Q$, so $|S|=Q/2$. Moreover, if $x^q+x+1=0$ for some $x\in\mathbb{F}_Q$, then $x^{q^2}=(x+1)^q=x$. Since $\gcd(2i,m)=1$, this forces $x\in\mathbb{F}_2$, contradicting $x^q+x=1$. Hence, the claim holds.
Now let $t \in S$, and choose $x \in \mathbb{F}_Q$ such that $t = x^q + x + 1$. For any $w \in \mathbb{F}_Q$, a direct calculation 
gives
\begin{align*}
H_b(x,tw)+H_b(x+1,tw+t)
&= \big( 0,\ t^{q+1}(w^q + w + 1) + b \big).
\end{align*}
Since $(x,tw) \neq (x+1,tw+t)$ and $H_b$ is injective, we have $t^{q+1}(w^q + w + 1) + b \neq 0$ for every~$w\in \mathbb{F}_Q$. Equivalently, $b/t^{q+1} \notin S$ for every $t \in S$, that is, $S\cap S'=\emptyset$, where $S'=\left\{b/t^{q+1}:t\in S\right\}$. Since $\gcd(q+1,Q-1)=1$, both sets are contained in $\F_Q^*$ and have cardinality $Q/2$. Therefore,
$|\mathbb{F}_Q^*|\ge|S\cup S'|=|S|+|S'|=Q$, contradicting $|\F_Q^*|=Q-1$. Therefore, \(H_b\) is not injective, and so $G_{0,a_2,a_3,0}$ does not permute $\mathbb{F}_Q^3$ when exactly one of $a_2, a_3$ is zero, completing the proof.
\end{proof}

We now consider the case $a_2a_3\neq0$. By
Lemma~\ref{lem:projective}, if $G_{0,a_2,a_3,0}$
permutes $\F_Q^3$, then its induced map on
$\PG(2,Q)$ is also a permutation. We use this
property to derive the following necessary conditions.

\begin{proposition}\label{pro:lines}
Suppose that $a_2a_3\ne0$ and that $G_{0,a_2,a_3,0}$ permutes $\F_Q^3$. Then $3\mid m$ and $a_2,a_3\not\in(\F_Q^*)^7$. Moreover, for each $\lambda\in\{a_3,a_3^{-q}\}$, the rational function \begin{equation}\label{eq:rational}
g_\lambda(t)=t^q\frac{\lambda t^N+a_2a_3}{\lambda t^N+1}
\end{equation}
is defined on $\F_Q^*$ and permutes $\F_Q^*$.
\end{proposition}
\begin{proof}
Since $G = G_{0,a_2,a_3,0}$ permutes $\F_Q^3$, by Lemma~\ref{lem:projective} the induced map $\bar{G}: [x:y:z] \mapsto [g_1:g_2:g_3]$ permutes $\mathrm{PG}(2,Q)$.
Note that $\bar{G}$ fixes the three coordinate points $[1:0:0]$, $[0:1:0]$, and $[0:0:1]$.
Thus, if $[x:y:z]$ is not a coordinate point, then its image $[g_1:g_2:g_3]$ cannot be a coordinate point either. Hence at most one of $g_1, g_2, g_3$ can be zero.

We now determine all points $[x:y:z]\in\PG(2,Q)$ such that $g_2=x^qz+y^{q+1}=0$. If $z=0$, then $y=0$, giving the coordinate point $[1:0:0]$. If $z\ne 0$, we normalize to $z=1$. Since $t \mapsto t^q$ permutes $\F_Q$, we may write $y = t^q$ for a unique $t \in \F_Q$. Then $g_2 = 0$ yields $x^q = y^{q+1} = t^{q(q+1)}$, so $x = t^{q+1}$.
The case $t=0$ gives the coordinate point $[0:0:1]$, while the remaining $Q-1$ points are $[t^{q+1}:t^q:1]$ with $t \in \F_Q^*$.  Therefore, excluding $[1:0:0]$ and $[0:0:1]$, the points satisfying $g_2 = 0$ are precisely $[t^{q+1}:t^q:1]$ with $t\in\F_Q^*$. Evaluating $g_1$ and $g_3$ at such a point and using $(q+1)^2 = N+q$, we obtain $g_1=t^q(t^N+a_2)$ and $g_3=1+a_3t^N$.
Since $[t^{q+1}:t^q:1]$ is not a coordinate point, we have $g_1 g_3 \ne 0$ for all $t \in \F_Q^*$. Moreover, because $\bar{G}$ permutes $\PG(2,Q)$, distinct $t \in \F_Q^*$ yield distinct points $[g_1:0:g_3]$ for $g_2 = 0$, so the ratios
\[
a_3\frac{g_1}{g_3} = t^q\frac{a_3 t^N + a_2 a_3}{a_3 t^N + 1} = g_{a_3}(t)
\]
are well-defined, pairwise distinct, and therefore exhaust $\F_Q^*$ as $t$ runs through $\F_Q^*$. Thus $g_{a_3}$ permutes~$\F_Q^*$.

Next, using the same argument, we find all points $[x:y:z]\in\PG(2,Q)$ satisfying $g_3=0$, where $g_3=a_3xy^q+z^{q+1}$.
If $y=0$, then $z=0$, which gives the point $[1:0:0]$.
If $y\ne 0$, normalizing to $y=1$ and setting $z=t$ yields $x = t^{q+1}/a_3$. The case $t=0$ gives $[0:1:0]$, and the remaining points are $[t^{q+1}/a_3:1:t]$ with $t\in\F_Q^*$, at which $g_1=t^q(a_3^{-q-1}t^N + a_2)$ and $g_2= 1 + a_3^{-q}t^N$. Again, $g_1 g_2 \ne 0$ for all $t\in\F_Q^*$, and $g_{a_3^{-q}}(t)=a_3g_1/g_2$
are well-defined and run through $\F_Q^*$ as $t$ varies over $\F_Q^*$. Hence $g_{a_3^{-q}}$ also permutes $\F_Q^*$.

Finally, the condition $g_1 g_3 \ne 0$ from the first case implies that $t^N \notin \{a_2, a_3^{-1}\}$ for every $t \in \F_Q^*$, which shows that the map $t \mapsto t^N$ is not surjective on $\F_Q^*$. Thus by~\eqref{eq:gcd}, we have $3 \mid m$.
Moreover, if $3\mid m$,~\eqref{eq:gcd} yields $\{t^N: t\in\F_Q^*\}=(\F_Q^*)^7$. It follows that $a_2,a_3^{-1}\not\in(\F_Q^*)^7$. The assertions follow.
\end{proof}

We next investigate the permutation property of the two rational functions obtained in Proposition~\ref{pro:lines} to derive a further restriction on the parameters \(a_2\) and \(a_3\). By comparing their power sums at a suitably chosen exponent, we establish the following necessary condition for \(m>3\).

\begin{proposition}\label{pro:a_2a_3=1}
Suppose that $m>3$ and $a_2a_3\ne0$.
If $G_{0,a_2,a_3,0}$ permutes $\F_Q^3$,
then $a_2a_3=1$.
\end{proposition}
\begin{proof}
For brevity, let $c=a_2a_3$ and $H=(Q-1)/7$, and let $[j]_n$ denote the least nonnegative residue of $j$ modulo $n$. By Proposition~\ref{pro:lines}, we have $3\mid m$, $a_3\notin(\F_Q^*)^7$, and $g_\lambda$ induces a permutation of $\F_Q^*$ for each $\lambda\in\{a_3,a_3^{-q}\}$.

Choose an integer $s$ satisfying $3\mid s$ and $0<s<m$, and let $D=2^s$ and $L=(D-1)/7$. By Lemma~\ref{lem:field_sum} and the fact that $0<D-1<Q-1$, we have
\begin{equation}\label{eq:g_sum_zero}
\begin{aligned}
0=\sum_{t\in\F_Q^*}g_\lambda(t)^{D-1}
&=\sum_{t\in\F_Q^*}
\left(t^q\frac{\lambda t^N+c}{\lambda t^N+1}\right)^{D-1}\\
&=\sum_{t\in\F_Q^*}t^{q(D-1)}(\lambda t^N+c)^{D-1}
  (1+\lambda t^N)^{Q-D}\\
&=\sum_{t\in\F_Q^*}t^{q(D-1)}
  \left(\sum_{r=0}^{D-1}c^{D-1-r}(\lambda t^N)^r\right)
   \left(\sum_{j=0}^{Q/D-1}(\lambda t^N)^{jD}\right)\\
&=\sum_{t\in\F_Q^*}t^{q(D-1)}\sum_{k=0}^{Q-1}c^{D-1-[k]_D}
   (\lambda t^N)^k\\
&=\sum_{k=0}^{Q-1}\lambda^kc^{D-1-[k]_D}\sum_{t\in\F_Q^*}t^{q(D-1)+Nk}.
\end{aligned}\end{equation}
Here, the third equality follows from $(1+\lambda t^N)^{Q-1}=1$. Indeed, $1+\lambda t^N\ne0$ for all $t\in\F_Q^*$ since $\lambda\notin(\F_Q^*)^7$.
The fourth equality follows from Char$(\F_Q)=2$ and $(X+c)^{D-1}=(X^D-c^D)/(X-c)=\sum_{r=0}^{D-1}c^{D-1-r}X^r$ and
$(1+X)^{Q-D}=(1-X^Q)/(1-X^D)=\sum_{j=0}^{Q/D-1}X^{jD}$.
The fifth equality is obtained by setting $k=jD+r$
and noting that $r=[k]_D$.

By Lemma~\ref{lem:field_sum}, the inner sum is $1$ if $Q-1\mid (q(D-1)+Nk)$ and is zero otherwise. We now determine all such $k$ satisfying the division condition. Since $\gcd(N,Q-1)=7$, $\gcd(q,H)=1$ and $0<L<H$,
there exists a unique integer $K$ with $1\le K<H$
such that $NK\equiv q(D-1)\pmod{Q-1}$.
Thus, $Nk+q(D-1)\equiv0\pmod{Q-1}$ if and only if
$k\equiv-K\pmod H$.
Since $0\le k\le Q-1=7H$, \eqref{eq:g_sum_zero}~yields
\begin{equation}\label{eq:seven_terms}
\sum_{j=1}^{7}
\lambda^{jH-K}c^{D-1-[jH-K]_D}=0.
\end{equation}

We now make the following claim, whose proof is
deferred to the end of the proof.

\medskip
\noindent\textbf{Claim.}
There exists $D=2^s$ with $3\mid s$ and $0<s<m$ such that the corresponding $K=K(s)$ satisfies $[K]_D>L$, where $D=2^s$ and $L=(D-1)/7$.
\medskip

Choose $s$ as in the claim. Since $H-L=D(2^{m-s}-1)/7$, we have $H\equiv L\pmod D$. Moreover, by the claim and the fact that $D-1=7L$, we have $L<[K]_D\le7L$. Thus, there exists a unique $v\in\{1,\ldots,6\}$ such that $vL<[K]_D\le(v+1)L$. It follows that
\[
[jH-K]_D=[jL-K]_D=
\begin{cases}
jL-[K]_D+D, & 1\le j\le v,\\
jL-[K]_D, & v<j\le7.
\end{cases}
\]
Substituting these expressions into
\eqref{eq:seven_terms} and  dividing by the common nonzero factor $\lambda^{-K}c^{[K]_D-1}$, we obtain
\begin{align*}
0&=\sum_{j=1}^{v}(\lambda^Hc^{-L})^j
+c^D\sum_{j=v+1}^{7}(\lambda^Hc^{-L})^j\\
&=(1+\lambda^{H}c^{-L})\left(\sum_{j=1}^{v}(\lambda^Hc^{-L})^j
+c^D\sum_{j=v+1}^{7}(\lambda^Hc^{-L})^j\right)\\
&=\left(\sum_{j=1}^{v}(\lambda^Hc^{-L})^j+\sum_{j=2}^{v+1}(\lambda^Hc^{-L})^j\right)
+c^D\left(\sum_{j=v+1}^{7}(\lambda^Hc^{-L})^j+\sum_{j=v+2}^{8}(\lambda^Hc^{-L})^j\right)\\
&=\lambda^Hc^{-L}+(1+c^D)(\lambda^Hc^{-L})^{v+1}+c^D(\lambda^Hc^{-L})^8.
\end{align*}
Dividing by $\lambda^Hc^{-L}$ yields $1+(1+c^D)(\lambda^Hc^{-L})^v+c^D(\lambda^Hc^{-L})^7=0.$
Since $7H=Q-1$ and $7L=D-1$, we have $(\lambda^Hc^{-L})^7
=\lambda^{Q-1}c^{1-D}=c^{1-D}$, and hence $1+c+(1+c^D)c^{-Lv}\lambda^{Hv}=0$. Applying this equality with $\lambda=a_3$ and $\lambda=a_3^{-q}$ and adding the resulting equalities, we have
\begin{equation}\label{eq:lambda_sum}
(1+c^D)c^{-Lv}\big(a_3^{Hv}+a_3^{-qHv}\big)=0.
\end{equation}
Since $a_3\notin(\F_Q^*)^7$, $a_3^H$ has multiplicative order $7$. Moreover, since $q=2^i$, we have $q\equiv1,2,4\pmod7$.
Together with $1\le v\le6$, this implies that
$7\nmid(q+1)v$. Hence,
$a_3^{Hv}+a_3^{-qHv}
=a_3^{-qHv}\big((a_3^H)^{(q+1)v}+1\big)\ne0,$
Therefore, \eqref{eq:lambda_sum} gives that $1+c^D=(1+c)^D=0$, and hence $c=1$.

\medskip
\noindent\textbf{Proof of the claim.}
Recall that $K$ is uniquely determined by $(q^2+q+1)K\equiv q(D-1)\pmod{Q-1}$, or equivalently, $(q+1+q^{-1})K\equiv D-1\pmod{Q-1}$.
Since $2^{m-i}\equiv q^{-1}\pmod{Q-1}$,
the latter congruence is invariant under replacing
$i$ by $m-i$. Thus, for any fixed $s$, the value
of $K$ remains unchanged under this replacement.

Let $i^*$ be the unique integer with $1\le i^*<m$
such that $ii^*\equiv1\pmod m$. By the above observation, we may assume that $i^*\le(m-1)/2$.  If $i^*=(m-1)/2$, then $i\equiv-2\pmod m$, so we may set $i=2$. Since $m\ge9$, we take $s=6$. Then $D=64$, $L=9$ and $K=12$, satisfying $[K]_D>L$, as desired.

Now suppose that $i^*<(m-1)/2$. Let $\ell=\left\lceil i^*/3\right\rceil$ and $s=[3\ell i]_m$. Since $\gcd(i^*,m)=1$ and $3\mid m$, we have $i^*<3\ell\le(m-3)/2$. In particular, $0<s<m$ and $3\mid s$.

Motivated by the identities $N(q-1)=q^3-1$ and $q^{3\ell}\equiv D\pmod{Q-1}$, we define the integer
$${\small V=\sum_{\substack{1\le j<3\ell\\ij\equiv1\pmod3}}2^{[ij]_m}
-\sum_{\substack{1\le j<3\ell\\ij\equiv2\pmod3}}2^{[ij]_m}.}$$
Since $3\mid m$ and $\gcd(i,m)=1$, we have $3\nmid i$. Thus, the condition $ij\equiv 1,2\pmod 3$ simply requires $3\nmid j$, so the summation indices $1\le j<3\ell$ in $V$ are precisely $j=3k+1$ and $j=3k+2$ for $0\le k\le \ell-1$.
Using $2^{[ij]_m}\equiv q^j\pmod{Q-1}$, we have
{\small\begin{align*}
V\equiv \sum_{\substack{1\le j<3\ell\\ij\equiv1\pmod3}} q^j
    -\sum_{\substack{1\le j<3\ell\\ij\equiv2\pmod3}} q^j
    &= \pm \sum_{k=0}^{\ell-1} \left(q^{3k+2} - q^{3k+1}\right) \\
    &=\pm(q^2 - q)\sum_{k=0}^{\ell-1} q^{3k} \pmod{Q-1}.
\end{align*}}
Multiplying both sides by $N$ and using $N(q-1)=q^3-1$ together with $(q^3-1)\sum_{k=0}^{\ell-1} q^{3k} = q^{3\ell}-1$, we obtain
\[
NV \equiv \pm q\bigl(N(q-1)\bigr)\sum_{k=0}^{\ell-1} q^{3k}
= \pm q(q^{3\ell}-1)\equiv \pm q\left(2^{[3\ell i]_m}-1\right)\equiv \pm q(D-1) \pmod{Q-1}.
\]
Since $NK\equiv q(D-1)\pmod{Q-1}$, we have $N(V\pm K)\equiv0\pmod{Q-1}$.
As $\gcd(N, Q-1)=7$ and $H=(Q-1)/7$, dividing through by $7$ gives $N(V\pm K)/7 \equiv 0 \pmod H$. It follows that $V \equiv \pm K \pmod H$, and hence $[V]_H \in \{K, H-K\}$.

We next show that $-H < V < 2H$ and $2L < [V]_D < D - L$. To prove this, we first note three properties of the exponents $[ij]_m$ occurring in $V$. Since $\gcd(i,m)=1$ and $3\ell < m$, these exponents are pairwise distinct.
Moreover, the exponent $m-1$ does not occur: if $[ij]_m = m-1$, then $j \equiv -i^* \pmod m$, which is impossible since $1 \le j < 3\ell \le (m-3)/2$ while $m-i^* > (m+1)/2$.
On the other hand, since $1 \le i^* < 3\ell$, taking $j = 3\ell - i^*$ gives $[ij]_m = [3\ell i - 1]_m = s-1$.
As $3 \mid s$, we have $s-1 \equiv 2 \pmod 3$, so the term $-2^{s-1}$ occurs in $V$.

Now recall that $2^{m-1}=(7H+1)/2$ and $H=1+2^3+\cdots+2^{m-3}$. Since the exponents occurring in the positive terms of $V$ are distinct integers of the form $3r+1$ ($0\le r<m/3$), the sum of the positive terms is strictly less than $2^1 + 2^4 + \cdots + 2^{m-2} = 2H$.
Similarly, the exponents in the negative terms are distinct integers of the form $3r+2$ excluding $m-1$, so the sum of the negative terms is at least $-(4H - 2^{m-1})$. Hence
$-H<(1-H)/2=-(4H - 2^{m-1})\le V < 2H$, which implies $[V]_H \in \{V-H,\, V,\, V+H\}$.

Similarly, to bound $[V]_D$ (where $D = 2^s = 7L+1$ and $L = 1+2^3+\cdots+2^{s-3}$), let $V_0$ be the sum of the terms in $V$ with exponents less than $s$. Then $V \equiv V_0 \pmod D$. Because the exponents are distinct and $-2^{s-1} = -D/2$ occurs in $V_0$, we have $-D<-4L\le V_0\le2L-D/2<0$.
Thus~$[V]_D=V_0+D$, and so $2L<D-4L\le[V]_D\le D+2L-D/2<D-L.$
Together with $H\equiv L\pmod D$ and $[V]_H\in\{V-H,\,V,\,V+H\}$, this implies
\[
[[V]_H]_D \in \bigl\{[V]_D-L,\,[V]_D,\,[V]_D+L\bigr\} \subseteq (L,D).
\]

Finally, suppose to the contrary that $[K]_D\le L$.
Since $H\equiv L\pmod D$ and $0\le [K]_D\le L<D$, we have $[H-K]_D=L-[K]_D\le L$ as well.
Because $[V]_H\in\{K,\,H-K\}$, it follows that $[[V]_H]_D\le L$ in either case, contradicting $[[V]_H]_D\in(L,D)$.
Therefore, $[K]_D>L$, completing the proof.
\end{proof}

With the preliminary results established above, we are now ready to prove Theorem~\ref{thm:main}.

\begin{proof}[Proof of Theorem~\ref{thm:main}]
By Proposition~\ref{pro:zero} we need only consider $a_2a_3\ne0$.

For $m=3$, we have $Q=8$. Let
$\alpha\in\F_8$ satisfy $\alpha^3+\alpha+1=0$.
By the complete classification in~\cite[Table~1]{Bartoli2027non-permutation},
the twelve pairs $(a_2,a_3)$ with $a_2a_3\neq0$
for $q=2$ are precisely $(a_2,a_3)=(a,a^{-1})$ or $(a,a^3)$, where $a\in\F_8^*\setminus\{1\}$.
For $q=4$, the corresponding pairs are obtained
by interchanging the two entries. In particular, $(a^3,a)=(b,b^5)$ with $b=a^3$, since $a^7=1$.
This gives the stated characterization for $m=3$.

 Let $m>3$ and suppose that $G=G_{0,a_2,a_3,0}$ is a permutation. Propositions~\ref{pro:lines} and \ref{pro:a_2a_3=1} give $3\mid m$, $a_2\notin(\F_Q^*)^7$ and $a_2a_3=1$.
Conversely, suppose that condition \textup{(ii)} holds.
Since $a_2a_3=1$, equation~\eqref{eq:rootdual} with $a_1=0$ becomes $X^N=a_2$. By~\eqref{eq:gcd}, we have $\gcd(N,Q-1)=7$. Then $\{x^N:x\in\F_Q^*\}=(\F_Q^*)^7$. Thus $a_2\notin(\F_Q^*)^7$ implies that
$X^N=a_2$ has no solution in $\F_Q$.
It follows from Lemma~\ref{lem:root} that
$G$ permutes~$\F_Q^3$.
This completes the proof.
\end{proof}

\section{Applications to the $C_u$ family and further constructions}\label{sec:applications}
In this section, we present two applications of the
results established in the previous sections.
We first characterize the permutation property of
the family $C_u$ given in~\eqref{eq:C_u} by reducing
it to the special case $G_{0,a_2,a_3,0}$ and applying
Theorem~\ref{thm:main}.
We then use Lemma~\ref{lem:root} to construct
further permutation members of the family
$G_{a_1,a_2,a_3,a_4}$ with nonzero parameters.

\subsection{Non-permutation property of
\texorpdfstring{$C_u$}{Cu}}\label{sec:cu}

\begin{corollary}\label{thm:cu}
Let $m>3$ be an integer and $u\in\F_{2^m}^*$.
Then $C_u$ in~\eqref{eq:C_u} cannot be a permutation of~$\F_{2^m}^3$.
\end{corollary}

\begin{proof}
If $m$ is even, then $\gcd(3,2^m-1)=3$. Since $C_u(x,0,0)=(x^3,0,0)$, the map $C_u$ cannot be injective. Hence $m$ must be odd. Next, we show that $C_u$ is linearly equivalent to $G_{0,u^{-1},u^4,0}$.
Indeed, substituting $(x,z/u,y)$ into $C_u$ and then interchanging the last two output coordinates
and multiplying the third output coordinate by $u^3$,
we obtain
$$G_{0,u^{-1},u^4,0}(x,y,z)=
\bigl(x^3+u^{-1}yz^2,\,x^2z+y^3,\,u^4xy^2+z^3\bigr),$$
with $q=2$. All these transformations are invertible, so $C_u$ permutes $\F_{2^m}^3$ if and only if $G_{0,u^{-1},u^4,0}$ does. By Theorem~\ref{thm:main}, since $m>3$, $G_{0,u^{-1},u^4,0}$ permutes $\F_{2^m}^3$ if and only if  $3\mid m$, $u^{-1}\notin(\F_{2^m}^*)^7$
and $u^4=u$. However, $u^4=u$ implies $u^3=1$. Since $m$ is odd, $\gcd(3,2^m-1)=1$, and hence $u=1$. This contradicts $u^{-1}\notin(\F_{2^m}^*)^7$.
Therefore, $C_u$ cannot be a permutation of $\F_{2^m}^3$.
\end{proof}

The above corollary completely resolves the permutation part of the conjecture of Beierle et al.~\cite[Conjecture~1]{BCLP2022}. Together with the result of Bartoli and Timpanella~\cite{BT2022} on the APN part, this settles the conjecture completely.

\subsection{Further permutations in
\texorpdfstring{$G_{a_1,a_2,a_3,a_4}$}{G}}
\label{sec:infinite}
Lemma~\ref{lem:root} allows us to construct further
permutation members of the family $G_{a_1,a_2,a_3,a_4}$
by finding suitable coefficients $a_1$ and $a_3$ for
which~\eqref{eq:rootdual} has no solution in $\F_Q$.
Interestingly, for every odd extension degree $m>3$,
such coefficients $a_1$ can always be found for any
given nonzero $a_3$, as shown in the following
proposition.

\begin{proposition}\label{prop:prescribed}
Suppose that $m>3$ is odd and $\gcd(i,m)=1$.
For every $a_3\in\F_Q^*$, there exists~$a_1\in\F_Q^*$ such that $G_{a_1,a_3^{-1},a_3,a_1a_3}$ permutes $\F_Q^3$.
\end{proposition}
\begin{proof}
By Lemma~\ref{lem:root}, it suffices to choose
$a_1\in\mathbb{F}_Q^*$ such that~\eqref{eq:rootdual} has no solution in $\mathbb{F}_Q$. Since $x\mapsto x^{q-1}$ permutes $\mathbb{F}_Q^*$
and $(q-1)N=q^3-1$, substituting $X=x^{q-1}$
into \eqref{eq:rootdual} and multiplying by $x$
yields $x^{q^3}+a_1^qx^q+a_3^{-1}x=0$. Since $x\neq0$, this is equivalent to $a_1^q=(x^{q^3}+a_3^{-1}x)/x^q$ for some $x\in\mathbb{F}_Q^*$.

We now define $h(x)=(x^{q^3}+a_3^{-1}x)/x^q$. The problem reduces to showing that $h$ is not surjective over $\mathbb{F}_Q^*$.
Because $a_1\mapsto a_1^q$ permutes $\mathbb{F}_Q$, if $h$ fails to cover all of $\mathbb{F}_Q^*$, we may pick $b\in\mathbb{F}_Q^*$ outside the image of $h$ and select $a_1\in\mathbb{F}_Q^*$ satisfying $a_1^q=b$. This choice guarantees that~\eqref{eq:rootdual} has no solution in $\mathbb{F}_Q$.

If $0\in\operatorname{Im}h$, then $|\operatorname{Im}h\cap\F_Q^*|\le Q-2$, since the domain $\F_Q^*$ has only $Q-1$ elements. Therefore, there exists
$b\in\F_Q^*\setminus\operatorname{Im}h$. In what follows, assume $0\notin\operatorname{Im}h$, i.e., $h(x)\neq 0$ for all $x\in\mathbb{F}_Q^*$. This condition is equivalent to $x^{q^3-1}=a_3^{-1}$ (or $X^N=a_3^{-1}$) having no solution in $\mathbb{F}_Q^*$.
By~\eqref{eq:gcd}, if $3\nmid m$, then $x\mapsto x^N$ is a permutation of $\mathbb{F}_Q$, so $X^N=a_3^{-1}$ necessarily has a solution. In other words, the equation has no solution only if $3\mid m$, and thus $m\ge9$. It follows that $\gcd(N,Q-1)=7<Q-1$, which implies $Q-1\nmid N$.

Suppose, to the contrary, that $h$ is surjective on $\F_Q^*$, i.e., $h$ is a permutation of $\F_Q^*$.
Therefore, $\sum_{x\in\F_Q^*}h(x)^N=\sum_{x\in\F_Q^*}x^N=0,$
where the last equality follows from $Q-1\nmid N$. We next compute this power sum directly. Since $N=1+q+q^2$, we have
\begin{align*}
h(x)^N&=\frac{(x^{q^3}+a_3^{-1}x)(x^{q^4}+a_3^{-q}x^q)
(x^{q^5}+a_3^{-q^2}x^{q^2})}{x^{q+q^2+q^3}}\\
&=x^{(q+q^2)(q^3-1)}+a_3^{-q^2}x^{q(q^3-1)}
+a_3^{-q}x^{q^2(q^3-1)}+a_3^{-q-q^2}
+a_3^{-1}x^{(q+q^2-1)(q^3-1)}\\
&\quad+a_3^{-1-q^2}x^{(q-1)(q^3-1)}
+a_3^{-1-q}x^{(q^2-1)(q^3-1)}+a_3^{-1-q-q^2}x^{-(q^3-1)}.
\end{align*}
Since $\gcd(q^3-1,Q-1)=7$, we have
$Q-1\mid k(q^3-1)$ if and only if $(Q-1)/7\mid k$.
As $\gcd(q,Q-1)=\gcd(q-1,Q-1)=\gcd(q+1,Q-1)=1$
and $(Q-1)/7>1$, none of
$q+q^2$, $q$, $q^2$, $q-1$, $q^2-1$, and $-1$
is divisible by $(Q-1)/7$. It remains to consider the fifth term, whose exponent is $(q+q^2-1)(q^3-1).$ Suppose to the contrary that $(Q-1)/7\mid q+q^2-1$. Then $Q-1\mid(q+q^2-1)(q^3-1)$, which yields $1+q^4+q^5\equiv q+q^2+q^3\pmod{Q-1}.$ Let $[j]_m$ denote the least nonnegative residue of $j$
modulo $m$. Since $q=2^i$, the above congruence becomes
\[
1+2^{[4i]_m}+2^{[5i]_m}
\equiv
2^{[i]_m}+2^{[2i]_m}+2^{[3i]_m}
\pmod{2^m-1}.
\]
Since $m\geq9$ and $\gcd(i,m)=1$, the integers $0,[i]_m,[2i]_m,[3i]_m,[4i]_m,[5i]_m$ are pairwise distinct. Moreover, both sides of the above congruence are positive integers less than $2^m-1$. Hence they must be equal as integers, contradicting the uniqueness of binary representations. Hence, $(Q-1)/7\nmid q+q^2-1$.
Therefore, only the constant term contributes to the
power sum, and hence $\sum_{x\in\mathbb F_Q^*}h(x)^N
=a_3^{-q-q^2}\neq0$, a contradiction.

Thus, $h$ is not surjective on $\mathbb{F}_Q^*$, completing the proof.
\end{proof}

\begin{remark}
Bartoli et al.~\cite[Section~7]{Bartoli2027non-permutation}
asked whether there exist infinitely many odd extension
degrees for which $G_{a_1,a_2,a_3,a_4}$ is a permutation
with a parameter tuple not of the form $(0,a_2,a_3,0)$
or $(a,1,1,a)$.
Proposition~\ref{prop:prescribed} answers this question
affirmatively. Indeed, for every odd $m>3$ and every
$a_3\in\F_Q\setminus\{0,1\}$, there exists
$a_1\in\F_Q^*$ such that
$G_{a_1,a_3^{-1},a_3,a_1a_3}$ permutes $\F_Q^3$.
Since $a_1\ne0$ and $a_3\ne1$, the resulting parameter
tuple is of neither of the two forms above.
\end{remark}

\section{Conclusion}\label{sec:conclusion}
In this paper, we have provided a complete characterization of the permutation property of the trivariate mapping $G(x, y, z) = (x^{q+1} + a_2 y z^q, x^q z + y^{q+1}, a_3 x y^q + z^{q+1})$ over $\mathbb{F}_{2^m}^3$, where $q = 2^i$ with $1 \le i < m$ and $\gcd(i, m) = 1$. By relating the permutation property of $G$ to its induced map on the projective plane $\mathrm{PG}(2, Q)$ and analyzing the power sums of the resulting rational functions over $\mathbb{F}_Q^*$, we proved that for $m > 3$ and $a_2 a_3 \neq 0$, $G$ permutes $\mathbb{F}_Q^3$ if and only if $m$ is odd with $3 \mid m$, $a_3 = a_2^{-1}$, and $a_2 \notin (\mathbb{F}_Q^*)^7$.

As immediate applications, we completely settled the permutation assertion of the conjecture proposed by Beierle et al.~\cite{BCLP2022}, thereby concluding the resolution of the entire conjecture. Furthermore, we proved that for every odd extension degree $m > 3$ and any $a_3 \in \mathbb{F}_Q^*$, one can always find $a_1 \in \mathbb{F}_Q^*$ such that $G_{a_1, a_3^{-1}, a_3, a_1 a_3}$ is a permutation of $\mathbb{F}_Q^3$, providing an affirmative answer to an open question posed by Bartoli et al.~\cite{Bartoli2027non-permutation}. A natural direction for future work is to obtain a complete classification of the general four-parameter family $G_{a_1, a_2, a_3, a_4}$ when $a_1$ and $a_4$ are not simultaneously zero.

\section*{Declarations}


\noindent{\bf Funding.}	Pingzhi Yuan was supported by the National Natural Science Foundation of China (Grant No. 12171163, No. 12571003). Danyao Wu was supported by the National Natural Science Foundation of China (Grants No. 12501006).

\medskip

\noindent\textbf{Conflict of interest.} There is no conflict of interest.
\medskip

\noindent\textbf{Data Availability.} No datasets were generated or analysed during the current study.

\noindent\textbf{Declaration of generative AI.} During the preparation of this work, the authors used generative AI tools to assist with literature searches, checking mathematical arguments, and improving the clarity and language of the manuscript. After using these tools, the authors independently reviewed and verified all mathematical statements, proofs, and references, and take full responsibility for the content of the current paper.


\begin{thebibliography}{10}

\bibitem{AGW2011} A. Akbary, D. Ghioca and Q. Wang, \emph{On constructing permutations of finite fields},  Finite Fields Appl. \textbf{17}(1) (2011), 51--67.

\bibitem{BT2022} D. Bartoli and M. Timpanella, \emph{On a conjecture on APN permutations}, Cryptogr. Commun. \textbf{14} (2022), 925--931.

\bibitem{Bartoli2027non-permutation}D. Bartoli, M. Pal, P. St\u{a}nic\u{a} and T. Toccotelli, \emph{Non-permutation phenomena in trivariate families over $\mathbb F_{2^m}$ and resolution of a conjecture}, Adv. Math. Commun. \textbf{27} (2027), 101097. 

\bibitem{Bartoli2026Infinie} D. Bartoli and P. St\u{a}nic\u{a}, \emph{Infinite families of APN permutations in constrained trivariate classes over $\F_{2^m}$},  \href{https://arxiv.org/abs/2603.15146} {arXiv:2603.15146} (2026).


\bibitem{BCLP2022} C. Beierle, C. Carlet, G. Leander and L. Perrin, \emph{A further study of quadratic APN permutations in dimension nine}, Finite Fields Appl. \textbf{81} (2022), 102049. 


\bibitem{BL2022} C. Beierle and G. Leander, \emph{New instances of quadratic APN functions}, IEEE Trans. Inform. Theory \textbf{68}(1) (2022), 670--678.

\bibitem{BihamShamir1991} E. Biham and A. Shamir, \emph{Differential cryptanalysis of DES-like cryptosystems}, J. Cryptology, \textbf{4} (1991), 3--72.

\bibitem{Carlet2021} C. Carlet, \emph{Boolean Functions for Cryptography and Coding Theory}, Cambridge University Press, Cambridge, 2021.

\bibitem{Hou2015} X. Hou, \emph{Permutation polynomials over finite fields---A survey of recent advances}, Finite Fields Appl. \textbf{32} (2015), 82--119.

\bibitem{GKplane2026} F. G\"olo\u{g}lu and L. K\"olsch, \emph{Commutative semifields from bijections of the Desarguesian plane}, \href{https://arxiv.org/abs/2605.14009}{arXiv:2605.14009} (2026).

\bibitem{GK2026} F. G\"olo\u{g}lu and L. K\"olsch, \emph{Triprojective almost perfect nonlinear permutations and functions}, \href{https://arxiv.org/abs/2605.17545}{arXiv:2605.17545} (2026).



\bibitem{LaigleChapuy2007} Y. Laigle-Chapuy,
\emph{Permutation polynomials and applications to coding theory}, Finite Fields Appl. \textbf{13} (2007), 58--70.


\bibitem{LK2024} K. Li and N. Kaleyski, \emph{Two new infinite families of APN functions in trivariate form},
IEEE Trans. Inform. Theory \textbf{70} (2024), 1436--1452.


\bibitem{Lidl1997}R. Lidl and H. Niederreiter, \emph{Finite Fields}, Cambridge University Press, Cambridge, 1997.

\bibitem{Handbook2013}  G.  Mullen and D. Panario (Eds.), \emph{Handbook of Finite Fields}, CRC Press, 2013.

\bibitem{Nyberg1994} K. Nyberg,
\emph{Differentially uniform mappings for cryptography},
in:Helleseth, T. (eds) Advances in Cryptology---EUROCRYPT '93, Lecture Notes in Comput. Sci., vol.~765,
Springer, 1994, pp.~55--64.


\bibitem{Quli2024Constricting_PG}
L. Qu and K. Li, \emph{Constructing permutation polynomials over {$\mathbb F_{q^3}$} from bijections of {$PG(2,q)$}}, Finite Fields Appl. \textbf{95} (2024), 102364.

\bibitem{Shi2025} C. Shi, J. Peng, H. Kan and J. Gao, \emph{On CCZ-equivalence of two new APN functions in trivariate form}, Des. Codes Cryptogr. \textbf{93} (2025), 4595--4625.
\end{thebibliography}

\end{document}